\documentclass[11pt]{amsart}

\usepackage[margin=1in,headheight=14pt]{geometry}
\usepackage[T1]{fontenc}
\usepackage[utf8]{inputenc}
\usepackage{lmodern}
\usepackage{amsmath,amssymb,amsthm,mathtools}
\usepackage{booktabs,array}
\usepackage{graphicx}
\usepackage{alltt}
\usepackage{microtype}
\usepackage{enumitem}
\usepackage[hidelinks]{hyperref}

\newtheorem{theorem}{Theorem}[section]
\newtheorem{lemma}[theorem]{Lemma}
\newtheorem{proposition}[theorem]{Proposition}
\newtheorem{corollary}[theorem]{Corollary}
\theoremstyle{definition}
\newtheorem{definition}[theorem]{Definition}

\theoremstyle{remark}
\newtheorem{remark}[theorem]{Remark}

\newcommand{\R}{\mathbb{R}}
\newcommand{\Z}{\mathbb{Z}}
\newcommand{\Q}{\mathbb{Q}}
\newcommand{\T}{\mathbb{T}}
\newcommand{\E}{\mathbb{E}}
\newcommand{\sinc}{\operatorname{sinc}}
\newcommand{\vol}{\operatorname{vol}}

\newcommand{\diag}{\operatorname{diag}}
\newcommand{\one}{\mathbf{1}}
\newsavebox{\leanbox}

\title[The measurable chromatic number of $\mathbb R^3$ is at least eight]{The measurable chromatic number of three-dimensional Euclidean space is at least eight}

\author{King Tat Wong}
\address{Independent Researcher, Hong Kong}
\email{info@amberlogydesignhouse.com}
\thanks{ORCID: \url{https://orcid.org/0009-0003-4009-3619}.}
\date{December 2026}


\begin{document}
\sbox0{\small$\bigcup\sum$}

\begin{abstract}
Let $m_1(\R^3)$ be the supremum of the upper densities of Lebesgue measurable sets in~$\R^3$ that contain no two points at Euclidean distance~$1$, and let $\chi_m(\R^3)$ be the least number of such sets needed to cover~$\R^3$. We prove that
\[
m_1(\R^3)\le \frac{57}{400}<\frac17,
\qquad\text{hence}\qquad
\chi_m(\R^3)\ge 8 .
\]
The previous lower bound $\chi_m(\R^3)\ge 7$ goes back to de Oliveira Filho and Vallentin (2010), and the best published density bound was $0.1532996$. The whole argument, from Lebesgue measure to the final statement about seven colours, has been checked by the kernel of the Lean~4 proof assistant; the formal statement uses only standard Mathlib vocabulary and depends on no axioms beyond the three standard ones of Lean. A second certificate, checked in exact rational arithmetic by a verifier that uses only the Python standard library, gives $m_1(\R^3)\le 70911/500000=0.141822$.

We also explain why $1/7$ is hard to reach. A randomly oriented lamellar phase of period $\sqrt2$ shows that every density bound obtained from the unit shell together with homogeneous two-point inequalities valid for that phase is at least $(2-\sqrt2)/4\approx0.146447>1/7$; this part has a short proof by hand. The new ingredient that breaks this barrier is a family of inequalities anchored at an occupied point: we expand the occupancy of concentric spheres around a point of the set in spherical harmonics, subtract the conditional mean, pass from occupied to arbitrary centres by a positive semidefinite bridge, use that unit chords of these spheres carry no mass, and cancel unknown three-point terms by re-rooting triangles at their three vertices.
\end{abstract}

\maketitle

\section{Introduction}
\label{sec:intro}

\subsection{The problem}
How many colours are needed to colour Euclidean space so that no two points at distance~$1$ receive the same colour? For the plane this is the Hadwiger--Nelson problem~\cite{Hadwiger1961,Soifer2009}; de Grey~\cite{deGrey2018} showed in 2018 that at least five colours are needed. In three dimensions the chromatic number $\chi(\R^3)$ is known to lie between $6$ and $15$: the lower bound comes from finite unit-distance graphs~\cite{Nechushtan2002,RadoicicToth2003} and the upper bound from an explicit periodic colouring of Coulson~\cite{Coulson2002}.

If one insists that the colour classes be Lebesgue measurable, analysis becomes available. The \emph{measurable chromatic number} $\chi_m(\R^n)$ is the least number of measurable sets, none containing two points at distance~$1$, that cover~$\R^n$. Falconer~\cite{Falconer1981} proved $\chi_m(\R^2)\ge 5$ long before the corresponding statement for $\chi(\R^2)$ was known. The basic link between colourings and densities is elementary: if
\[
m_1(\R^n):=\sup\bigl\{\overline\delta(A):A\subset\R^n\text{ measurable},\ \|x-y\|\ne1\text{ for all }x,y\in A\bigr\}
\]
denotes the largest upper density of a measurable set avoiding distance~$1$ (Section~\ref{sec:prelim}), then a cover by $k$ such sets forces $k\,m_1(\R^n)\ge 1$, and a bound $m_1(\R^n)<1/k$ forces $\chi_m(\R^n)\ge k+1$. The density $m_1$ was studied by Larman and Rogers~\cite{LarmanRogers1972} and by Székely~\cite{Szekely1984}; lower bounds by explicit constructions go back to Croft~\cite{Croft1967}.

\begin{figure}[t]
\centering
\includegraphics[width=\textwidth]{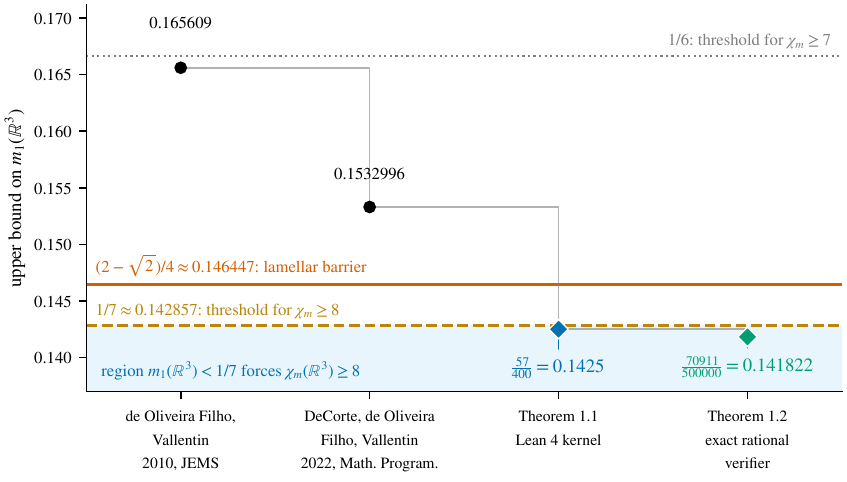}
\caption{Published upper bounds for $m_1(\R^3)$ (circles) and the bounds of this paper (diamonds). A bound below the dashed line $1/7$ implies $\chi_m(\R^3)\ge8$. The solid line is the lamellar barrier of Theorem~\ref{thm:lamellar}: no certificate made of the unit shell and homogeneous two-point inequalities whose rows hold for the lamellar phase can go below it. The diamonds are Theorem~\ref{thm:main}, checked by the Lean kernel, and Theorem~\ref{thm:sharp}, checked by the exact rational verifier.}
\label{fig:progression}
\end{figure}

In 2010 de Oliveira Filho and Vallentin~\cite{OV2010} recast the problem as an infinite-dimensional linear program over Fourier transforms, in the spirit of the Delsarte bound for codes~\cite{DGS1977} and of the Cohn--Elkies bound for sphere packings~\cite{CohnElkies2003}. Table~3.1 of~\cite{OV2010} gives $m_1(\R^3)\le 0.165609<1/6$, hence $\chi_m(\R^3)\ge 7$. Bachoc, DeCorte, de Oliveira Filho and Vallentin~\cite{BDOV2014} developed spectral bounds for general operators, Bachoc, Passuello and Thiery~\cite{BPT2015} improved the density bounds in dimensions $4$ to $24$, and DeCorte, de Oliveira Filho and Vallentin~\cite{DOV2022} strengthened the linear program by completely positive and Boolean quadric constraints on finite point configurations, obtaining $m_1(\R^3)\le0.1532996$. An earlier, unrefereed preprint of the author~\cite{Wong2026a} obtained $0.149564$ by adding finite configurations that contain exact unit distances; this is still above $1/7\approx0.142857$. Figure~\ref{fig:progression} summarizes the published bounds.

\subsection{Main results}
Throughout, \emph{unit-avoiding} means containing no two points at Euclidean distance exactly~$1$, and $[a,b]^3$ denotes a closed cube.

\begin{theorem}[Kernel-checked density bound]
\label{thm:main}
Let $S\subset\R^3$ be Lebesgue measurable and unit-avoiding. Then for every $L>2$,
\[
\vol\bigl(S\cap[1,L-1]^3\bigr)\le \frac{57}{400}\,L^3 .
\]
Consequently $m_1(\R^3)\le 57/400=0.1425<1/7$ and $\chi_m(\R^3)\ge 8$.
\end{theorem}

Every step of the proof of Theorem~\ref{thm:main}, including the measure theory, the Fourier analysis, the spherical harmonic analysis and the verification of the finite certificate, has been checked by the Lean~4 kernel. The formal statement is reproduced in Section~\ref{sec:lean}; it mentions only measurable sets, sums of squares of coordinates, finite index types and set union, and its axiom report lists exactly the three standard axioms of Lean.

\begin{theorem}[Sharper bound]
\label{thm:sharp}
$m_1(\R^3)\le \dfrac{70911}{500000}=0.141822$.
\end{theorem}

The proof of Theorem~\ref{thm:sharp} is the same as that of Theorem~\ref{thm:main} with a larger certificate. Its finite part, including the radial floor, is verified in exact rational arithmetic by the verifier of Section~\ref{sec:verifier}, which uses only the Python standard library and runs in about two minutes; it has not been formalized.

The third result identifies a structural reason why a new idea is needed to reach $1/7$. (All previously published bounds, including that of~\cite{Wong2026a}, lie above $(2-\sqrt2)/4$; we do not claim that the earlier methods are homogeneous in the sense below.) A certificate is \emph{homogeneous} if it consists of the unit shell and of two-point inequalities whose constant term equals the sum of their pair coefficients (Definition~\ref{def:homogeneous}); such inequalities are insensitive to the density, and they hold for the uncorrelated phase.

\begin{theorem}[Lamellar barrier]
\label{thm:lamellar}
Every homogeneous certificate whose rows are also valid for the randomly oriented lamellar phase of period $\sqrt2$ and duty cycle $1/2$ certifies a density bound of at least
\[
\frac{2-\sqrt2}{4}\approx 0.1464466>\frac17 .
\]
\end{theorem}

Theorem~\ref{thm:lamellar} is proved by hand in Section~\ref{sec:lamellar}. The cube bound of Theorem~\ref{thm:main} also gives a completely explicit finite form of the colouring statement.

\begin{corollary}
\label{cor:cube}
Seven measurable unit-avoiding sets cannot cover the cube $[1,2399]^3$.
\end{corollary}

\begin{proof}
By Theorem~\ref{thm:main} with $L=2400$, the seven sets together cover at most $7\cdot\frac{57}{400}\cdot 2400^3=13\,789\,440\,000$ units of volume of the cube, whose volume is $2398^3=13\,789\,468\,792$.
\end{proof}

\begin{remark}[The chromatic number without measurability]
\label{rem:chi}
Theorems~\ref{thm:main} and~\ref{thm:sharp} say nothing unconditional about $\chi(\R^3)$, for which the best known bounds remain $6\le\chi(\R^3)\le15$. Davies~\cite{Davies2026} proved $\chi(\R^d)=\chi_m(\R^d)$ for $d\ge4$, and Koshelev, Kupavskii and Voronov~\cite{KKV2026} reduced the equality $\chi(\R^3)=\chi_m(\R^3)$ to a hypothesis stated in their paper. Under that hypothesis Theorem~\ref{thm:main} would give $\chi(\R^3)\ge8$; we do not assume it anywhere.
\end{remark}

\subsection{Ideas of the proof}
\label{sec:ideas}
Fix a measurable unit-avoiding set, periodize it on a large torus, and let $\rho$ be its density. All classical Fourier bounds use the two-point function: the probability $\rho\,h(r)$ that two random points at distance $r$ both lie in the set. Its spherical average is the integral of $\sinc(2\pi r\xi)$ against a probability measure $\mu$ on frequencies with an atom of mass $\rho$ at the origin, and unit avoidance says $h(1)=0$. A certificate is a function $F$ whose integral against $\mu$ is bounded above for every admissible set; if $F\ge-\lambda$ on $[0,\infty)$, the atom at the origin yields $\rho\le (B+\lambda)/(F(0)+\lambda)$.

Section~\ref{sec:lamellar} shows that homogeneous two-point constraints that hold for the lamellar phase cannot get below $(2-\sqrt2)/4$. This covers every homogeneous constraint whose derivation does not use unit avoidance, for instance through exact unit distances inside a configuration, because a lamellar set is a genuine measurable set that merely fails to avoid distance~$1$; its two-point function satisfies all such constraints, and its spectral measure defeats every such $F$ (Remark~\ref{rem:scope}). Even more instructive is a set of density exactly $1/7$: a face-centred cubic arrangement of balls in which only $1.899\%$ of the unit sphere around an occupied point is occupied (Figure~\ref{fig:lamellar}). Any proof of $m_1<1/7$ has to detect such rare collisions.

We detect them by looking at the set from one of its own points. Around an occupied point $x_0$ we place eleven concentric spheres of radii $R_1,\dots,R_{11}$ and record their occupancy. Five mechanisms turn this into linear inequalities for $\mu$:
\begin{enumerate}[label=(\roman*),leftmargin=2.2em]
\item \emph{Unit chords.} If two points of the spheres of radii $R_i,R_j$ are at distance $1$, they are never both occupied, so the anchored correlation $Z_{ij}$ vanishes at one angle $t^*_{ij}$.
\item \emph{Mean subtraction.} The zero-th spherical harmonic moment of the occupancy is not $\rho^2$ but the square of a conditional mean; its covariance is positive semidefinite. Adjoining the centre itself as a degenerate shell of radius $0$, and the unit sphere (which is empty around an occupied point), we work with thirteen shells.
\item \emph{Occupancy bridge.} Positive semidefinite moment matrices for an occupied centre are dominated by those for an arbitrary centre, because the difference is a Gram matrix over vacant centres; the latter are products of spherical Bessel functions integrated against~$\mu$.
\item \emph{Re-rooting.} The same triangle seen from each of its three vertices gives the same unknown three-point number. Unknown three-point terms are cancelled orbit by orbit against two-point terms that dominate them.
\item \emph{Boolean inequalities.} Pointwise inequalities among the occupancies of the centre and of two points on two shells, averaged over angles with polynomial weights.
\end{enumerate}
Section~\ref{sec:toy} works through all of these on a single right isosceles triangle with unit hypotenuse, where every number can be checked by hand. Section~\ref{sec:shells} proves the general inequality, Section~\ref{sec:certificates} describes the two certificates and how they were found, and Section~\ref{sec:lean} describes the machine verification.

\section{Preliminaries}
\label{sec:prelim}

\subsection{Densities and periodization}
For a measurable $A\subset\R^3$ let
\[
\overline\delta(A)=\limsup_{L\to\infty}\ \sup_{t\in\R^3}\frac{\vol\bigl(A\cap(t+[0,L]^3)\bigr)}{L^3}.
\]
The definition of $m_1(\R^3)$ in Section~\ref{sec:intro} uses this upper density; all bounds below are uniform in $t$, so they apply equally to densities computed in fixed cubes or in balls.

\begin{lemma}[Periodization]
\label{lem:periodize}
Let $A\subset\R^3$ be measurable and unit-avoiding, $L>2$ and $t\in\R^3$. Then $S=(A\cap(t+[1,L-1]^3))+L\Z^3$ is measurable, $L\Z^3$-periodic and unit-avoiding, and its density on the torus $\T_L^3=\R^3/L\Z^3$ is $\vol(A\cap(t+[1,L-1]^3))/L^3$.
\end{lemma}

\begin{proof}
Two points of $S$ in the same translate $z+t+[1,L-1]^3$ come from two points of $A$. Two points in different translates differ in some coordinate by at least $L-(L-2)=2>1$.
\end{proof}

Since $\vol(A\cap(t+[0,L]^3))\le \vol(A\cap(t+[1,L-1]^3))+L^3-(L-2)^3$, a bound $\rho\le\rho_\star$ for the torus density of every periodized set, valid for every $L>2$, gives $m_1(\R^3)\le\rho_\star$.

\subsection{The spectral measure}
Let $S$ be measurable, unit-avoiding and $L\Z^3$-periodic, $f=\one_S$ on $\T_L^3$ with the probability Haar measure, $\rho=\E f$ and $\widehat f(m)=\E[f(x)e^{-2\pi i m\cdot x/L}]$ for $m\in\Z^3$. Parseval gives $\sum_m|\widehat f(m)|^2=\E f^2=\rho$, and the autocorrelation is
\[
\alpha(y)=\E[f(x)f(x+y)]=\sum_{m\in\Z^3}|\widehat f(m)|^2\cos\frac{2\pi m\cdot y}{L},
\]
with absolute convergence. Averaging over $y$ on the sphere of radius $r$ and using $\int_{S^2}e^{ik\cdot u}\,d\sigma(u)=\sinc(|k|)$, where $\sigma$ is the rotation-invariant probability measure on $S^2$ and $\sinc x=\sin x/x$, we get the spherical average $\overline\alpha(r)=\sum_m|\widehat f(m)|^2\sinc(2\pi r|m|/L)$. If $\rho>0$, define the probability measure
\[
\mu=\mu_S=\frac1\rho\sum_{m\in\Z^3}|\widehat f(m)|^2\,\delta_{|m|/L}\qquad\text{on }[0,\infty).
\]
Its atom at the origin has mass $|\widehat f(0)|^2/\rho=\rho$.

\begin{lemma}
\label{lem:two-point}
For $r>0$ let $h(r)=\overline\alpha(r)/\rho$ be the conditional probability that a random point at distance $r$ from a random point of $S$ lies in $S$. Then
\[
h(r)=\int_0^\infty\sinc(2\pi r\xi)\,d\mu(\xi),\qquad h(1)=0 .
\]
\end{lemma}

\begin{proof}
The formula is the spherical average above divided by $\rho$. If $x\in S$ and $|y|=1$ then $x+y\notin S$, so $\alpha(y)=0$ for every unit vector $y$.
\end{proof}

\begin{proposition}[Density inversion]
\label{prop:inversion}
Let $F:[0,\infty)\to\R$ be bounded and continuous with $F(0)=\Phi$ and $F\ge-\lambda$, where $\Phi+\lambda>0$. If $\int F\,d\mu_S\le B$ for every measurable, unit-avoiding, periodic $S$ of positive density, then every such $S$ has density $\rho\le(B+\lambda)/(\Phi+\lambda)$, and $m_1(\R^3)\le (B+\lambda)/(\Phi+\lambda)$.
\end{proposition}

\begin{proof}
Splitting off the atom, $B\ge\int F\,d\mu\ge\rho\Phi-\lambda(1-\rho)$. Rearrange, and use Lemma~\ref{lem:periodize}.
\end{proof}

\subsection{Spherical harmonics and spherical Bessel functions}
Let $\Pi_\ell$ be the orthogonal projection of $L^2(S^2,\sigma)$ onto spherical harmonics of degree $\ell$ and $P_\ell$ the Legendre polynomial with $P_\ell(1)=1$. With an orthonormal basis $(Y_{\ell k})_k$ of degree-$\ell$ harmonics in $L^2(\sigma)$, the addition theorem reads $\sum_kY_{\ell k}(u)Y_{\ell k}(v)=(2\ell+1)P_\ell(u\cdot v)$. For $t\in(-1,1)$ let $\sigma_t$ be the rotation-invariant probability measure on pairs $(u,v)\in S^2\times S^2$ with $u\cdot v=t$. The Funk--Hecke formula gives, for $g,g'\in L^2(\sigma)$,
\begin{equation}
\label{eq:funk}
\int g(u)g'(v)\,d\sigma_t(u,v)=\sum_{\ell\ge0}P_\ell(t)\,\langle\Pi_\ell g,\Pi_\ell g'\rangle,
\end{equation}
the series converging absolutely because $|P_\ell|\le1$ and $\sum_\ell\|\Pi_\ell g\|\,\|\Pi_\ell g'\|\le\|g\|\,\|g'\|$.

The spherical Bessel function $j_\ell$ is given by $i^\ell j_\ell(x)=\frac12\int_{-1}^1e^{ixt}P_\ell(t)\,dt$, and the plane wave expansion is $e^{ik\cdot u}=\sum_\ell(2\ell+1)i^\ell j_\ell(|k|)P_\ell(\hat k\cdot u)$. From the integral formula, $|j_\ell|\le1$ and $|j_\ell(x)-j_\ell(y)|\le|x-y|/2$; the addition theorem at $u=v$ gives $\sum_\ell(2\ell+1)j_\ell(x)^2=1$; and $j_0=\sinc$.

\section{The lamellar barrier}
\label{sec:lamellar}

This section proves Theorem~\ref{thm:lamellar} with pencil and paper. Write $\kappa_S(d)=(\overline\alpha(d)-\rho^2)/(\rho-\rho^2)$ for the normalized two-point correlation; by Section~\ref{sec:prelim},
\[
\kappa_S(d)=\int_{(0,\infty)}\sinc(2\pi d\xi)\,d\nu_S(\xi),\qquad \nu_S=\frac{\mu_S-\rho\,\delta_0}{1-\rho},
\]
and $\nu_S$ is a probability measure on $(0,\infty)$. The \emph{uncorrelated phase} is the formal limit $\kappa\equiv0$, i.e.\ $\nu=\delta_\infty$.

\begin{definition}
\label{def:homogeneous}
A \emph{homogeneous certificate} consists of a weight $w_s>0$ on the unit shell and finitely many rows $c$, each with a weight $w_c\ge0$, distances $d_{c,p}>0$ and real coefficients $\alpha_{c,p}$ ($p=1,\dots,n_c$), such that
\[
F(\xi)=w_s\sinc(2\pi\xi)+\sum_cw_c\sum_p\alpha_{c,p}\sinc(2\pi d_{c,p}\xi)\ \ge\ -\lambda\qquad(\xi\ge0).
\]
A row is \emph{valid} for a correlation function $\kappa$ if $\sum_p\alpha_{c,p}(1-\kappa(d_{c,p}))\ge0$. With $\beta_c=\sum_p\alpha_{c,p}$ and $B=\sum_cw_c\beta_c$, the certified bound is $\rho_{\rm cert}=(B+\lambda)/(w_s+B+\lambda)$.
\end{definition}

If every row is valid for the correlation function $\kappa_S$ of every periodic unit-avoiding set $S$, then $\rho_{\rm cert}$ is an upper bound for its density: integrating $F\ge-\lambda$ against $\nu_S$ and using $\kappa_S(1)=-\rho/(1-\rho)$ (Lemma~\ref{lem:two-point}) gives $-\lambda\le-w_s\rho/(1-\rho)+B$, that is, $\rho\le\rho_{\rm cert}$. Homogeneity means precisely that the rows involve no density-dependent constant.

\begin{figure}[t]
\centering
\includegraphics[width=\textwidth]{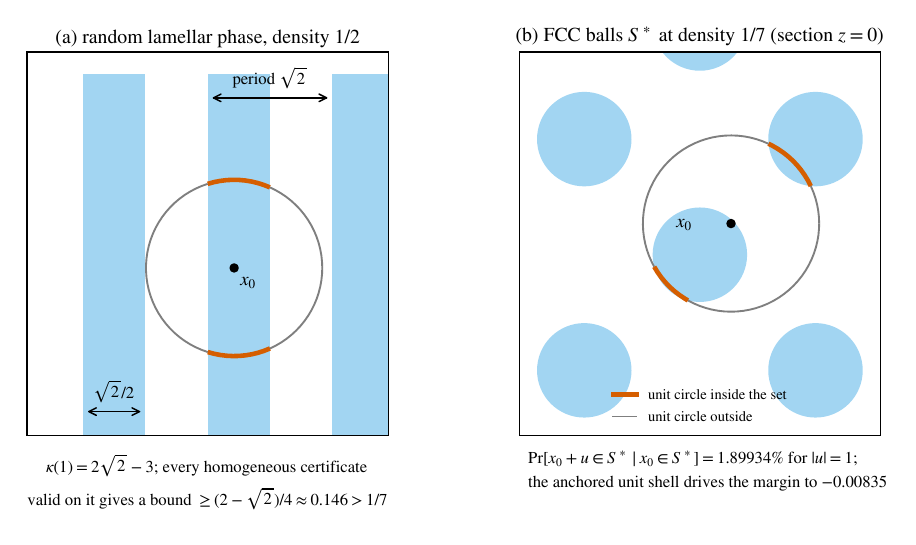}
\caption{(a) A section of the lamellar phase through the normal of the slabs. The unit circle around an occupied point meets the phase in the highlighted arcs; averaged over orientations, the correlation at distance~$1$ is $2\sqrt2-3$, and this alone pins every homogeneous certificate valid for this phase above $(2-\sqrt2)/4$. (b) The section $z=0$ of the face-centred cubic arrangement $S^\ast$ of balls of density exactly $1/7$ (centre distance $371/200$). The unit circle around $x_0$ meets both its own ball and a neighbouring ball. Over the whole unit sphere, the occupied fraction is $1.89934\%$; the anchored unit-shell inequality detects this, while all other inequalities of the sharper certificate are satisfied by~$S^\ast$.}
\label{fig:lamellar}
\end{figure}

\begin{proof}[Proof of Theorem~\ref{thm:lamellar}]
Let $P=\sqrt2$, and let $g(s)=\one[(s\bmod P)<P/2]$ be the $P$-periodic square wave of duty cycle $1/2$. For $\theta$ uniform on $S^2$ and $\phi$ uniform on $[0,P)$, independent, the random set $X=\{x:g(\theta\cdot x+\phi)=1\}$ is the randomly oriented lamellar phase (Figure~\ref{fig:lamellar}a). It has density $1/2$.

\emph{Step 1: the one-dimensional correlation.} Let $R(s)=\frac1P\int_0^Pg(\tau)g(\tau+s)\,d\tau$. It is even and $P$-periodic, and $R(s)=\frac12-\frac sP$ for $0\le s\le\frac P2$, so $R(s)=\frac sP-\frac12$ for $\frac P2\le s\le P$.

\emph{Step 2: the three-dimensional correlation at distance $1$.} For $|u|=d$, the projection $\theta\cdot u$ is uniform on $[-d,d]$ (Archimedes), so
\[
\Pr[0\in X,\ u\in X]=\frac1{2d}\int_{-d}^{d}R(s)\,ds=\frac1d\int_0^dR(s)\,ds .
\]
For $d=1$, since $P/2=1/\sqrt2<1<P$,
\[
\int_0^1R=\int_0^{1/\sqrt2}\Bigl(\frac12-\frac s{\sqrt2}\Bigr)ds+\int_{1/\sqrt2}^1\Bigl(\frac s{\sqrt2}-\frac12\Bigr)ds
=\frac{1}{4\sqrt2}+\Bigl(\frac{1}{4\sqrt2}-\frac12+\frac1{2\sqrt2}\Bigr)=\frac{\sqrt2-1}{2}.
\]
With density $1/2$ the normalized correlation is $\kappa_{\rm lam}(d)=4\Pr[0\in X,u\in X]-1$, so
\[
\kappa_{\rm lam}(1)=2(\sqrt2-1)-1=2\sqrt2-3\approx-0.171573 .
\]
(Duty cycle $1/2$: on $[1,2]$, $\int_0^1R=P/4+1/(2P)-1/2$ is minimized only at $P=\sqrt2$ by the arithmetic--geometric mean inequality; for $P\ge2$, $\int_0^1R=1/2-1/(2P)\ge1/4$, so $\kappa_{\rm lam}(1)\ge0$; for $0<P<1$, $\int_0^P(R-1/4)=0$, so $1=mP+r$ ($0\le r<P$) gives $\int_0^1(R-1/4)=\int_0^r(R-1/4)\ge-P/32>-1/32$ (least at $3P/4$), hence $\kappa>-1/8>2\sqrt2-3$. For $\delta\in(0,1)$ and $x=\delta(1-\delta)\in(0,1/4]$, $\min_{P>0}\kappa_{P,\delta}(1)=-x/(\sqrt{1-2x}+1-x)$, attained on $1<P<1/\max(\delta,1-\delta)$ (outside which $\kappa_{P,\delta}(1)\ge-1/8$); it decreases in $x$, so the minimum is only at $x=1/4$ ($\delta=1/2$, $P=\sqrt2$).)

\emph{Step 3: the spectral measure.} The triangle wave $4R-1$ is even, continuous and piecewise linear with values in $[-1,1]$, and its uniformly convergent cosine series is
\[
4R(s)-1=\sum_{k\ge0}\frac{8}{\pi^2(2k+1)^2}\cos\frac{2\pi(2k+1)s}{P}.
\]
Averaging over $s\in[0,d]$ termwise gives $\kappa_{\rm lam}(d)=\int\sinc(2\pi d\xi)\,d\nu_{\rm lam}(\xi)$ with
\[
\nu_{\rm lam}=\sum_{k\ge0}\frac{8}{\pi^2(2k+1)^2}\,\delta_{(2k+1)/\sqrt2},
\]
a probability measure because $\sum_k(2k+1)^{-2}=\pi^2/8$.

\emph{Step 4: the barrier.} Integrate $F\ge-\lambda$ against $\nu_{\rm lam}$ and use validity of each row for $\kappa_{\rm lam}$, that is $\sum_p\alpha_{c,p}\kappa_{\rm lam}(d_{c,p})\le\beta_c$:
\[
-\lambda\le\int F\,d\nu_{\rm lam}=w_s\kappa_{\rm lam}(1)+\sum_cw_c\sum_p\alpha_{c,p}\kappa_{\rm lam}(d_{c,p})\le-(3-2\sqrt2)\,w_s+B .
\]
Hence $B+\lambda\ge(3-2\sqrt2)w_s$. Since $t\mapsto t/(w_s+t)$ increases on $(0,\infty)$,
\[
\rho_{\rm cert}=\frac{B+\lambda}{w_s+B+\lambda}\ge\frac{3-2\sqrt2}{4-2\sqrt2}=\frac{(3-2\sqrt2)(4+2\sqrt2)}{8}=\frac{2-\sqrt2}4 .
\]
Finally $\frac{2-\sqrt2}4>\frac17$ is equivalent to $10>7\sqrt2$, that is, to $100>98$.
\end{proof}

\addtolength{\textfloatsep}{-4pt}

\begin{remark}[Scope of Theorem~\ref{thm:lamellar}]
\label{rem:scope}
The hypothesis on the rows holds automatically for a large class of inequalities. Take $\theta=e_1$ and $\phi=0$: the set $X_0=\{x:g(x_1)=1\}$ is measurable, $L\Z^3$-periodic for every $L\in\sqrt2\,\mathbb N$ and of density $1/2$, and every realization of the lamellar phase is congruent to it. Since the first coordinate of a uniform point on the sphere of radius $d$ is uniform on $[-d,d]$, Step~2 applies to $X_0$ itself, so $\kappa_{X_0}=\kappa_{\rm lam}$. Thus $\kappa_{\rm lam}$ is the correlation function of a genuine measurable set, which fails only unit avoidance: $\kappa_{\rm lam}(1)=2\sqrt2-3>-1$, whereas $\kappa_S(1)=-\rho/(1-\rho)$ for unit-avoiding~$S$. Consequently every homogeneous row that is valid for $\kappa_S$ for all periodic measurable $S$ of density $1/2$, unit-avoiding or not, is valid for $\kappa_{\rm lam}$ and subject to the barrier. This includes every homogeneous row coming from a quadratic form that is nonnegative on the whole Boolean cube, such as the triangle and hypermetric inequalities, and more generally every homogeneous consequence of Boolean quadric or complete positivity constraints on a configuration whose derivation never uses $X_iX_j=0$ for a pair with $|v_i-v_j|=1$. A certificate built from~\eqref{eq:row} in Section~\ref{sec:rows} and a shell block leaves this scope only through a non-homogeneous row or through a unit-distance constraint violated by $X_0$. The first need not be violated by $X_0$: if $Q$ is nonnegative on the whole Boolean cube but $Q(1,\dots,1)>0$, then $\beta_c>F_c(0)$ (since $F_c(0)=-\sum_{i<j}B_{ij}$ and $\beta_c=\sum_i A_i$) and the row is density-sensitive. The Boolean constraints of~\cite{DOV2022} are of this kind and reach $0.1532996$, still above $(2-\sqrt2)/4$. The second is a unit-distance exclusion, as in~\cite{Wong2026a}, whose bound $0.149564$ is likewise above the barrier, or an anchored unit chord as in Section~\ref{sec:shells}. Both occur in Section~\ref{sec:certificates}. Of the finite rows other than the unit shell, seven in the certificate of Theorem~\ref{thm:main} and eight in that of Theorem~\ref{thm:sharp} are homogeneous ($\beta_c=F_c(0)$, equivalently $Q(1,\dots,1)=0$), and the other nine rows of each certificate satisfy $\beta_c>F_c(0)$; all sixteen, respectively seventeen, are nonnegative on the whole cube, so $X_0$ violates none of them. The constraint it does violate is the unit shell. The set $S^\ast$ of density exactly $1/7$ shows why that constraint is not redundant: on $S^\ast$ the sharper certificate still has margin $+0.0426513>0$ when every non-shell finite row, homogeneous or not, is kept together with the shell block and the unit-edge inequality is removed, and only that inequality, which sees the rare unit-distance collisions directly, makes the margin negative.
\end{remark}
\addtolength{\textfloatsep}{4pt}

\subsection*{A near miss at density \texorpdfstring{$1/7$}{1/7}}
Theorem~\ref{thm:lamellar} shows that a successful certificate must contain inequalities that distinguish genuine unit avoidance from a weak negative correlation at distance~$1$. The following example shows how weak the violation can be. Let $a=371/200$, a three-decimal rational close to the spacing $1.836$ at which, for density $1/7$, same-ball and nearest-neighbour collisions balance and $h_{S^\ast}(1)$ is minimized at about $0.0188$, and place balls of radius $b=a\,(3/(28\sqrt2\,\pi))^{1/3}\approx0.535932$ at the points of the face-centred cubic lattice with nearest-neighbour distance~$a$. Four balls per cubic cell of side $\sqrt2\,a$ give density exactly $1/7$. The set $S^\ast$ is not unit-avoiding: its balls have diameter $1.0719>1$, and neighbouring balls are at gap $a-2b\approx0.783<1$. But the conditional probability that a random point at distance~$1$ from a random point of $S^\ast$ lies in $S^\ast$ is only
\[
h_{S^\ast}(1)=0.0189934195\ldots,
\]
of which $0.0065922\ldots$ comes from the same ball and $0.0124013\ldots$ from the twelve nearest neighbours. Indeed, $x\,h_{S^\ast}(x)$ is a piecewise polynomial in~$x$, built from the volume $\pi(2b-t)^2(t+4b)/12$ of the intersection of two balls of radius~$b$ at distance~$t$, and every integral of $\sinc$ terms and Bessel products against $\mu_{S^\ast}$ reduces, by the first formula of Lemma~\ref{lem:two-point} (which does not use unit avoidance) and the addition theorem, to an integral of a polynomial; the accompanying script \texttt{verify\_fcc\_and\_stats.py} evaluates them in closed form with $60$ significant digits and confirms $h_{S^\ast}(1)$ by an independent quadrature over the lattice. For the certificate of Theorem~\ref{thm:sharp}, the weighted margin of the unit-edge inequality on $S^\ast$ is $-0.0509968$, the other seventeen finite inequalities contribute $+0.0015504$, the anchored shell inequality contributes $+0.0411009$, and the total is $-0.0083455<0$. Without the unit-edge inequality, the total would be $+0.0426513$. (For the certificate of Theorem~\ref{thm:main} the total is $-0.0084352$.) So every ingredient except unit avoidance itself is consistent with density $1/7$, and the certificate must, and does, feel collisions of a few percent.

\section{A worked example: one triangle and one shell}
\label{sec:toy}

All mechanisms of Section~\ref{sec:ideas} already appear for one shell and one triangle. Let $S$ be periodic, measurable and unit-avoiding of density $\rho>0$, let $x$ be uniform on the torus, $H=f(x)$, and fix the radius $r=1/\sqrt2$, so that points in orthogonal directions lie at distance exactly~$1$ and the unit chord sits at $t^*=0$, where $P_\ell(0)$ vanishes for every odd~$\ell$. Define the shell occupancy $g(u)=f(x+ru)$ for $u\in S^2$, its spherical mean $m=\int g\,d\sigma$, and
\[
h=\rho^{-1}\E[Hm]=h(r),\qquad U^\ell=\rho^{-1}\E\bigl[H\|\Pi_\ell g\|^2\bigr],\qquad G^\ell=\rho^{-1}\E\|\Pi_\ell g\|^2 .
\]
Here $\rho^{-1}\E[H\,\cdot\,]$ is the expectation $\E_o$ conditional on $x\in S$.

\begin{figure}[t]
\centering
\includegraphics[width=\textwidth]{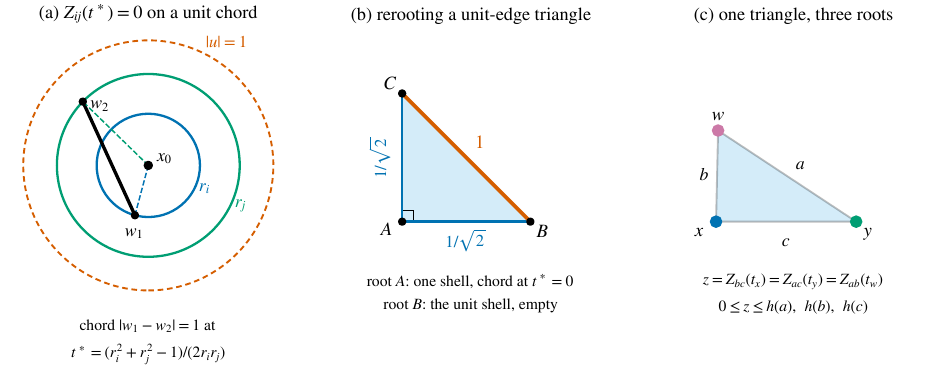}
\caption{(a) Two of the eleven shells of the certificate, radii $0.413$ and $0.731$, around an occupied centre. A chord of length $1$ joins them at the cosine $t^\ast$; the anchored correlation vanishes there. The dashed unit sphere is empty. (b) The worked example of Section~\ref{sec:toy}: from $A$ the unit hypotenuse is a chord of one shell, from $B$ it is a radius of the empty unit sphere. (c) A general triangle with sides $a,b,c$: the three roots give the same three-point number $z$, which is bounded by each pair probability.}
\label{fig:shells}
\end{figure}

\emph{Step 1: the triangle and its two roots.} Let $A$ be an occupied point and $B=A+ru$, $C=A+rv$ with $u\perp v$. Then $|AB|=|AC|=1/\sqrt2$ and $|BC|=1$: the triangle $ABC$ is right isosceles with unit hypotenuse (Figure~\ref{fig:shells}b). Seen from the root $A$, the pair $(B,C)$ is a pair of points on one shell at angle $\pi/2$. Seen from the root $B$, the point $C$ lies on the unit sphere around $B$, which is empty when $B$ is occupied. Either way $f(B)f(C)=0$, so by~\eqref{eq:funk}
\begin{equation}
\label{eq:toy-zero}
0=\rho^{-1}\E\Bigl[H\int g(u)g(v)\,d\sigma_0\Bigr]=\sum_{\ell\ge0}P_\ell(0)\,U^\ell .
\end{equation}
The re-rooting identity in its general form (Lemma~\ref{lem:reroot}) says that the two roots compute the same three-point number; here that number is zero.

\emph{Step 2: Legendre values.} $P_\ell(0)=0$ for odd $\ell$, and $P_{2q}(0)=(-1)^q\binom{2q}q4^{-q}$: $P_2(0)=-\frac12$, $P_4(0)=\frac38$, $P_6(0)=-\frac5{16}$, $P_8(0)=\frac{35}{128}$, and $|P_{2q}(0)|$ decreases in $q$.

\emph{Step 3: mean subtraction.} Since $g$ takes values in $\{0,1\}$, $\sum_\ell U^\ell=\rho^{-1}\E[H\int g^2]=h$. The zero mode is $U^0=\E_o[m^2]$ while $h=\E_o[m]$, so
\[
\begin{pmatrix}1&h\\h&U^0\end{pmatrix}=\E_o\Bigl[\begin{pmatrix}1\\m\end{pmatrix}\begin{pmatrix}1&m\end{pmatrix}\Bigr]\succeq0,
\qquad\text{that is,}\qquad U^0\ge h^2 .
\]
The constant entry $1$ is the occupancy of the centre itself, a shell of radius $0$.

\emph{Step 4: a hand bound.} From~\eqref{eq:toy-zero}, Step 2 and $U^\ell\ge0$,
\[
U^0=-\sum_{\ell\ge1}P_\ell(0)U^\ell\le\frac12\sum_{\ell\ge1}U^\ell=\frac12(h-U^0),
\]
so $U^0\le h/3$, and with Step 3, $h^2\le h/3$. Thus
\[
h(1/\sqrt2)\le\tfrac13:
\]
around an occupied point, at most one third of the sphere of radius $1/\sqrt2$ is occupied on average. This is the conditional, averaged form of Witsenhausen's bound for sets on $S^2$ without orthogonal pairs~\cite{Witsenhausen1974}.

\emph{Step 5: the occupancy bridge.} The bound in Step 4 involves the unknown $U^\ell$. Since $0\le H\le1$,
\[
G^\ell-U^\ell=\rho^{-1}\E\bigl[(1-H)\|\Pi_\ell g\|^2\bigr]\ge0,
\]
and, by the plane wave expansion, $G^\ell=(2\ell+1)\int j_\ell(\sqrt2\pi\xi)^2\,d\mu(\xi)$ is a linear function of $\mu$. Keeping only the negative Legendre values in~\eqref{eq:toy-zero},
\[
h^2\le U^0\le\sum_{\ell\equiv2\ (4)}|P_\ell(0)|\,U^\ell\le\sum_{\ell\equiv2\ (4)}|P_\ell(0)|\,(2\ell+1)\int j_\ell(\sqrt2\pi\xi)^2\,d\mu(\xi).
\]
\emph{Step 6: tangent and tail.} The left side is quadratic in $\mu$; it is replaced by its tangent $h^2\ge2h_0h-h_0^2$ at any $h_0$. With $h=\int\sinc(\sqrt2\pi\xi)\,d\mu$ we obtain, for every $h_0$,
\begin{equation}
\label{eq:toy-row}
\int\Bigl(2h_0\sinc(\sqrt2\pi\xi)-\sum_{\ell\equiv2\ (4)}|P_\ell(0)|(2\ell+1)j_\ell(\sqrt2\pi\xi)^2\Bigr)d\mu(\xi)\le h_0^2 .
\end{equation}
Only finitely many $\ell$ can be handled explicitly; for $\ell\ge\ell_1$ one uses $|P_\ell(0)|\le|P_{\ell_1}(0)|$ and $\sum_{\ell\ge\ell_1}(2\ell+1)j_\ell^2=1-\sum_{\ell<\ell_1}(2\ell+1)j_\ell^2$.

Inequality~\eqref{eq:toy-row} has exactly the shape of the shell part of our certificates: a combination of $\sinc$ terms and products of spherical Bessel functions, bounded by a constant. It is valid for every unit-avoiding set, and it uses unit avoidance only through a unit chord seen from an occupied centre. For the near miss $S^\ast$ of Section~\ref{sec:lamellar} the identity~\eqref{eq:toy-zero} is false: a positive fraction of right isosceles triangles with unit hypotenuse have all three vertices in $S^\ast$. The full certificate of Theorem~\ref{thm:sharp} turns this into the negative margin $-0.0083455$ reported there.

\section{Inequalities anchored at an occupied point}
\label{sec:shells}

\subsection{Shell moments}
Let $S$ be measurable, unit-avoiding and periodic, of density $\rho>0$, and $f=\one_S$. Replacing $S$ by a Borel subset $S_0\subset S$ with $\vol(S\setminus S_0)=0$ changes neither unit avoidance, nor $\rho$, nor $\mu_S$, so we assume that $S$ is Borel; then for every $x$ the slices $u\mapsto\one_S(x+R_iu)$ below are Borel functions on $S^2$. Fix radii $0<R_1<\dots<R_n$, all different from $1$, and write $R_{n+1}=1$. With $x$ uniform, $H=f(x)$ and $g_i(u)=f(x+R_iu)$, define for $1\le i,j\le n+1$
\[
h_i=\rho^{-1}\E\Bigl[H\int g_i\,d\sigma\Bigr]=h(R_i),\quad
U^\ell_{ij}=\rho^{-1}\E\bigl[H\langle\Pi_\ell g_i,\Pi_\ell g_j\rangle\bigr],\quad
G^\ell_{ij}=\rho^{-1}\E\langle\Pi_\ell g_i,\Pi_\ell g_j\rangle,
\]
and, for $t\in(-1,1)$, the anchored and unanchored correlations
\[
Z_{ij}(t)=\rho^{-1}\E\Bigl[H\int g_i(u)g_j(v)\,d\sigma_t\Bigr],\qquad
G_{ij}(t)=\rho^{-1}\E\Bigl[\int g_i(u)g_j(v)\,d\sigma_t\Bigr].
\]

\begin{lemma}
\label{lem:moments}
\begin{enumerate}[label=\textup{(\alph*)},leftmargin=2.2em]
\item $Z_{ij}(t)=\sum_\ell P_\ell(t)U^\ell_{ij}$ and $G_{ij}(t)=\sum_\ell P_\ell(t)G^\ell_{ij}$, with $\sum_\ell|U^\ell_{ij}|\le\sqrt{h_ih_j}$; moreover $\sum_\ell U^\ell_{ii}=h_i$.
\item $G^\ell_{ij}=(2\ell+1)\int j_\ell(2\pi R_i\xi)\,j_\ell(2\pi R_j\xi)\,d\mu(\xi)$.
\item Each $U^\ell$ and each $G^\ell-U^\ell$ is positive semidefinite, and so is the $(n+1)\times(n+1)$ matrix $\begin{pmatrix}1&h^{\mathsf T}\\h&U^0\end{pmatrix}$, where $h=(h_1,\dots,h_n)$ and $U^0$ is restricted to the indices $1,\dots,n$.
\item The row and column of $U^\ell$ indexed by the unit shell $n+1$ vanish.
\end{enumerate}
\end{lemma}

\begin{proof}
(a) Apply~\eqref{eq:funk} for fixed $x$ and take expectations; the bound follows from Cauchy--Schwarz, and the last identity from $g_i^2=g_i$. (b) Expand $f$ in its Fourier series; the cross terms $m\ne m'$ vanish on averaging over $x$, and for each $m$ the degree-$\ell$ part of $u\mapsto e^{2\pi iR_im\cdot u/L}$ is $(2\ell+1)i^\ell j_\ell(2\pi R_i|m|/L)P_\ell(\hat m\cdot u)$, whose inner products are $(2\ell+1)j_\ell(\cdot)j_\ell(\cdot)$ by the addition theorem. (c) $U^\ell$ and $G^\ell-U^\ell$ are expectations of Gram matrices weighted by $H\ge0$ and by $1-H\ge0$. The last matrix is $\E_o[(1,m)^{\mathsf T}(1,m)]$ with $m_i=\int g_i\,d\sigma$. (d) If $H=1$ then $x\in S$, so $g_{n+1}\equiv0$.
\end{proof}

\begin{lemma}[Unit chords]
\label{lem:chord}
If $|R_i-R_j|<1<R_i+R_j$ and $t^*_{ij}=(R_i^2+R_j^2-1)/(2R_iR_j)$, then $Z_{ij}(t^*_{ij})=0$.
\end{lemma}

\begin{proof}
For $u\cdot v=t^*_{ij}$ the points $x+R_iu$ and $x+R_jv$ are at distance $1$, so $g_i(u)g_j(v)=0$.
\end{proof}

\begin{lemma}[Re-rooting]
\label{lem:reroot}
Let a triangle have side lengths $a,b,c$, and let $z=z(a,b,c)$ be $\rho^{-1}$ times the probability that all three vertices of a uniformly translated and uniformly rotated copy lie in $S$. If $a,b,c$ are shell radii, then
\[
z=Z_{bc}(t_x)=Z_{ac}(t_y)=Z_{ab}(t_w),\qquad 0\le z\le\min\{h(a),h(b),h(c)\},
\]
where $t_x,t_y,t_w$ are the cosines of the angles at the three vertices.
\end{lemma}

\begin{proof}
Rooting at a vertex means translating the triangle so that this vertex is $x$; translation by a vertex vector preserves the Haar measure on the torus, and the new pair of edges differs from the old one by a rotation, under which the Haar measure on rotations is invariant. The bounds hold because the three-point event is contained in each two-point event.
\end{proof}

For a polynomial weight we use Bernstein densities. For $k\ge0$ and $0\le a\le k$ let $\beta_a$ be the density of $t=2s-1$ when $s$ has the Beta$(a+1,k-a+1)$ law, and $\mu_{a\ell}=\int_{-1}^1\beta_aP_\ell\,dt$; then $\mu_{a\ell}=0$ for $\ell>k$ and $\mu_{a\ell}$ is rational. Put $\overline Z{}^a_{ij}=\int\beta_aZ_{ij}=\sum_{\ell\le k}\mu_{a\ell}U^\ell_{ij}$ and $\overline G{}^a_{ij}=\sum_{\ell\le k}\mu_{a\ell}G^\ell_{ij}$.

\begin{lemma}[Boolean inequalities]
\label{lem:boolean}
For all $i,j\le n$ and $a\le k$,
\[
0\le\overline Z{}^a_{ij}\le\min\{h_i,\ \overline G{}^a_{ij}\},\qquad
\overline Z{}^a_{ij}\ge h_i+h_j-1,\qquad
\overline Z{}^a_{ij}\ge\overline G{}^a_{ij}+h_i-1 .
\]
\end{lemma}

\begin{proof}
Integrate against $\beta_a\,d\sigma_t\,dt$ and take $\rho^{-1}\E$ of the pointwise inequalities $Hg_ig_j\ge0$, $Hg_i(1-g_j)\ge0$, $(1-H)g_ig_j\ge0$, $H(1-g_i)(1-g_j)\ge0$ and $(1-H)g_i(1-g_j)\ge0$, using $\rho^{-1}\E\int g_i=1$.
\end{proof}

\subsection{The anchored shell inequality}
A \emph{shell block} consists of the radii above and the following rational data: a symmetric matrix $T$ supported on pairs satisfying the hypothesis of Lemma~\ref{lem:chord}; a list of roles $(i,j,q,w)$, each describing the triangle with sides $R_i,R_j,R_q$ seen from the vertex where the sides $R_i$ and $R_j$ meet, with signed weight $w$; supplies $(i,j,q;s_0,s_1,s_2)$ with $s_\nu\ge0$, attached to the shells $i,j,q$; a vector $\tau$ with negative entries; entrywise nonnegative $n\times n$ matrices $H_a,V_a,F_a,X_a,Y_a$ for $a=0,\dots,k$; a scalar $b_0$ and a vector $z\in\Q^n$; and positive semidefinite $(n+1)\times(n+1)$ matrices $W_\ell$ for $\ell$ in a finite set $\mathcal L$, with principal $n\times n$ blocks $E_\ell$ (and $E_\ell=0$ for $\ell\notin\mathcal L$). Let $t_{ijq}=(R_i^2+R_j^2-R_q^2)/(2R_iR_j)$ be the cosine of that angle, and let $\Gamma_\ell$ be the symmetric matrix obtained by adding, for each role, $w\,P_\ell(t_{ijq})$ to the entry $(i,i)$ if $i=j$, and $\frac w2P_\ell(t_{ijq})$ to each of the entries $(i,j)$ and $(j,i)$ if $i\ne j$. For $\ell\ge0$ let
\[
M_\ell=\bigl(T_{ij}P_\ell(t^*_{ij})\bigr)_{ij}+\Gamma_\ell-\diag(\tau)+\sum_{a=0}^k\mu_{a\ell}\,\Bigl(H_a-V_a+\operatorname{sym}(F_a-X_a-Y_a)\Bigr),
\]
where $\operatorname{sym}(A)=\frac12(A+A^{\mathsf T})$.

\begin{proposition}
\label{prop:shell}
Assume
\begin{enumerate}[label=\textup{(C\arabic*)},leftmargin=2.6em]
\item $\begin{pmatrix}b_0&z^{\mathsf T}\\ z&M_0\end{pmatrix}\succeq0$;
\item $M_\ell+E_\ell\succeq0$ for every $\ell\ge1$;
\item for every unordered triple of radii, the total role weight of its triangle is at most the total supply attached to it.
\end{enumerate}
Then every periodic, measurable, unit-avoiding $S$ of positive density satisfies
\[
\int\Psi\,d\mu_S\le\beta,\qquad \Psi(\xi)=\sum_{i\le n}c_i\sinc(2\pi R_i\xi)-\sum_{\ell\ge0}\ \sum_{i,j\le n+1}(2\ell+1)\,\gamma^\ell_{ij}\,j_\ell(2\pi R_i\xi)j_\ell(2\pi R_j\xi),
\]
where $\beta=b_0+\sum_a\sum_{ij}(X_a+Y_a)_{ij}$, $\gamma^\ell=\sum_a\mu_{a\ell}(H_a-X_a)$ (extended by zero to the unit shell) plus $W_\ell$ for $\ell\in\mathcal L$, and
\[
c_i=2z_i+\tau_i-\sigma_i+\sum_{a,j}\bigl(-F_a+X_a+Y_a\bigr)_{ij}+\sum_{a,j}(Y_a)_{ji},
\]
with $\sigma_i$ the total supply attached to the shell $i$.
\end{proposition}

\begin{proof}
Let $Q=\sum_{\ell\ge0}\langle M_\ell,U^\ell\rangle$; it converges absolutely by Lemma~\ref{lem:moments}(a).

\emph{Lower bound.} Pair the matrix in (C1) with the positive semidefinite matrix $\begin{pmatrix}1&-h^{\mathsf T}\\-h&U^0\end{pmatrix}$, which is $\E_o[(1,-m)^{\mathsf T}(1,-m)]$: this gives $\langle M_0,U^0\rangle\ge2z\cdot h-b_0$. By (C2), $\langle M_\ell,U^\ell\rangle\ge-\langle E_\ell,U^\ell\rangle$. By Lemma~\ref{lem:moments}(d) the extension of $U^\ell$ by the unit shell is zero on the extra row and column, so $\langle E_\ell,U^\ell\rangle=\langle W_\ell,U^\ell_{\rm ext}\rangle\le\langle W_\ell,G^\ell_{\rm ext}\rangle$ by Lemma~\ref{lem:moments}(c). Hence $Q\ge2z\cdot h-b_0-\sum_{\ell\in\mathcal L}\langle W_\ell,G^\ell_{\rm ext}\rangle$.

\emph{Upper bound.} Sum the four parts of $M_\ell$ over $\ell$ using Lemma~\ref{lem:moments}(a). The unit-chord part contributes $\sum T_{ij}Z_{ij}(t^*_{ij})=0$ by Lemma~\ref{lem:chord}. The role part contributes $\sum w\,z(R_i,R_j,R_q)$ by Lemma~\ref{lem:reroot}; grouping by triangles and using (C3) together with $0\le z\le h$, it is at most $\sum_i\sigma_ih_i$. The diagonal part contributes $-\sum_i\tau_ih_i$. The Bernstein part contributes $\sum_a\langle H_a-V_a+\operatorname{sym}(F_a-X_a-Y_a),\overline Z{}^a\rangle$, which by Lemma~\ref{lem:boolean} is at most
\[
\sum_a\Bigl(\langle H_a,\overline G{}^a\rangle+\sum_{ij}(F_a)_{ij}h_i-\sum_{ij}(X_a)_{ij}\bigl(\overline G{}^a_{ij}+h_i-1\bigr)-\sum_{ij}(Y_a)_{ij}(h_i+h_j-1)\Bigr).
\]
Comparing the two bounds, collecting the coefficients of $h_i=\int\sinc(2\pi R_i\xi)\,d\mu$ and expressing $\overline G{}^a$ and $G^\ell$ through Lemma~\ref{lem:moments}(b) gives the claim.
\end{proof}

\begin{remark}
\label{rem:conditions}
Condition (C2) involves infinitely many $\ell$. In our certificates it is checked exactly for $\ell\le24$; for $24<\ell\le1024$ it follows from diagonal dominance, using exact or upward-rounded values of $|P_\ell|$ at the finitely many cosines involved; and for $\ell>1024$ from the Bernstein inequality $|P_\ell(t)|\le\sqrt{2/(\pi\ell)}\,(1-t^2)^{-1/4}$, which makes the off-diagonal part smaller than the diagonal $-\tau$. All cosines $t^*_{ij}$ and $t_{ijq}$ are rational because the radii are.
\end{remark}

\subsection{Finite configurations}
\label{sec:rows}
The second type of inequality is classical~\cite{OV2010,DOV2022}. Let $v_1,\dots,v_p\in\R^3$, and let $Q(X)=\sum_iA_iX_i+\sum_{i<j}B_{ij}X_iX_j$ be a quadratic form with integer coefficients that is nonnegative at every $X\in\{0,1\}^p$ with $X_iX_j=0$ whenever $|v_i-v_j|=1$ (a \emph{legal mask}). Then, with $X_i=f(x+\Theta v_i)$ for uniform $x$ and uniform rotation $\Theta$,
\begin{equation}
\label{eq:row}
\sum_{i<j}(-B_{ij})\int\sinc(2\pi|v_i-v_j|\xi)\,d\mu(\xi)\le\sum_iA_i .
\end{equation}
The pairs at distance exactly~$1$ need not have $B_{ij}=0$, but they contribute $\int\sinc(2\pi\xi)\,d\mu=h(1)=0$. The two-point configuration $\{v_1,v_2\}$ with $|v_1-v_2|=1$ and $Q=-X_1X_2$ is the unit-shell inequality $h(1)\le0$.

\section{The certificates and the proofs of Theorems~\ref{thm:main} and~\ref{thm:sharp}}
\label{sec:certificates}

A certificate is a nonnegative combination of finitely many inequalities~\eqref{eq:row} and of one shell block (Proposition~\ref{prop:shell}). Adding them gives a radial profile
\[
F(\xi)=\sum_{d}c_d\sinc(2\pi d\xi)+\sum_{(\ell,a,b)}c_{\ell,a,b}\,j_\ell(2\pi a\xi)j_\ell(2\pi b\xi)
\]
and a constant $B$ with $\int F\,d\mu_S\le B$ for every admissible $S$. Coefficients of the same distance are added only when the squared distances are equal as rational numbers.

\subsection{The finite configurations}
\label{sec:finite}
The certificate for Theorem~\ref{thm:main} uses seventeen configurations with $92$ points in total, all with rational coordinates (up to a common rational scale per configuration, so that all squared distances are rational): the unit edge; four triangles; two layered configurations with $12$ and $4$ points; four flexible configurations with $5$, $13$, $13$ and $5$ points; and six mirror-symmetric configurations with $5,3,3,5,5,5$ points. Besides the unit edge, only the configuration \texttt{mirror-1-112} contains a pair at distance exactly~$1$. Their quadratic forms are nonnegative on all $20\,731$ legal masks; in fact every row other than the unit edge is nonnegative on the whole Boolean cube (Remark~\ref{rem:scope}). The certificate for Theorem~\ref{thm:sharp} uses eighteen configurations with $97$ points and $78\,067$ legal masks, including a $16$-point configuration with two hubs. The complete data are listed in Appendix~\ref{app:data}.

\subsection{The shell block}
\label{sec:block}
Both certificates use the eleven radii
\[
\tfrac{147}{1000},\ \tfrac{67}{250},\ \tfrac{321}{1000},\ \tfrac{413}{1000},\ \tfrac{27}{50},\ \tfrac{333}{500},\ \tfrac{731}{1000},\ \tfrac{417}{500},\ \tfrac{49}{50},\ \tfrac{521}{500},\ \tfrac{117}{100},
\]
together with the radius-$0$ shell of the tangent matrix (C1) and the unit shell of the matrices $W_\ell$, for $\ell\in\mathcal L=\{1,2,3,4,6,7\}$. The Bernstein degree is $k=3$. For Theorem~\ref{thm:main}, $T$ is supported on $21$ pairs of radii, there are $120$ roles and $36$ supplies, and no triangle orbit is overdrawn; for Theorem~\ref{thm:sharp} there are $23$ unit-chord pairs, $144$ roles and $51$ supplies, distributed over $88$ orbits ($62$ with strict surplus, $26$ balanced). All positive semidefiniteness conditions are checked by exact Gaussian elimination over~$\Q$.

After adding the finite inequalities, the profile of Theorem~\ref{thm:main} has $167$ distinct $\sinc$ distances and $484$ Bessel products with $\ell\le7$; that of Theorem~\ref{thm:sharp} has $180$ and $485$. The constants are
\begin{align*}
B&=\tfrac{344113121165634167}{2500000000000000000}, &
\Phi&=F(0)=\tfrac{622383122508440149}{625000000000000000}, &
\lambda&=\tfrac{1064525866417671793}{214375000000000000000}
\end{align*}
for Theorem~\ref{thm:main}, so that
\[
\frac{B+\lambda}{\Phi+\lambda}=\frac{57}{400},
\]
and $B=\frac{344131122163295629}{2500000000000000000}$, $\Phi=\frac{622394601832075013}{625000000000000000}$, $\lambda=\frac{1118233340102317621843}{268180625000000000000000}$ for Theorem~\ref{thm:sharp}, so that $(B+\lambda)/(\Phi+\lambda)=70911/500000$. Numerically $B\approx0.137645$, $\Phi\approx0.995813$ and $\lambda\approx0.0049657$, respectively $\lambda\approx0.0041697$.

\subsection{The radial floor}
\label{sec:floor}

\begin{theorem}
\label{thm:floor}
For the profile $F$ of Theorem~\ref{thm:main}, $F(\xi)\ge-\lambda$ for all $\xi\ge0$. The same holds for the profile and the constant $\lambda$ of Theorem~\ref{thm:sharp}.
\end{theorem}

\begin{figure}[t]
\centering
\includegraphics[width=\textwidth]{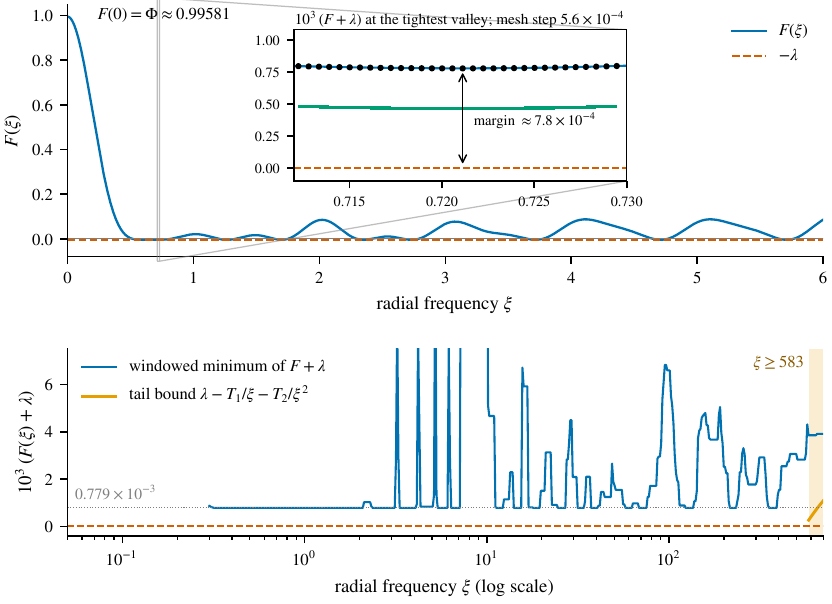}
\caption{The radial profile $F$ of Theorem~\ref{thm:main} and the floor $-\lambda$. Inset: $F+\lambda$ near its smallest value, with the nodes of the formal mesh (dots) and the curvature lower bound on each mesh interval (green); the margin is about $7.8\times10^{-4}$. Bottom: the minimum of $F+\lambda$ over the window $[\xi-\delta,\xi+\delta]$, $\delta=\max(0.4,0.05\xi)$, on a logarithmic scale, and the analytic tail bound, which takes over at $\xi=583$.}
\label{fig:profile}
\end{figure}

\begin{proof}
The proof has three parts; Figure~\ref{fig:profile} shows the profile.

\emph{Enclosures at nodes.} At a rational node $\xi$, each $\sinc(2\pi d\xi)$ is enclosed by reducing the argument modulo $\pi/2$ with a rational enclosure of $\pi$ (from Machin's formula) and evaluating alternating Taylor polynomials with rigorous remainders; each $j_\ell(2\pi a\xi)$ is enclosed either by its alternating power series, for small arguments, or by Rayleigh's closed form in $\sin$, $\cos$ and powers of $1/x$ for $\ell\le7$, for large arguments. Distances are enclosed from their exact squares; distinct squared distances are never merged.

\emph{Between nodes.} If $|F''|\le C$ on $[\xi_0,\xi_1]$ then $F\ge\min\{F(\xi_0),F(\xi_1)\}-C(\xi_1-\xi_0)^2/8$ there. Using $|\sinc''|\le\frac13$ and the analogous bounds for products of spherical Bessel functions, one obtains $|F''|\le C_0$ on $[0,7]$ and $|F''(\xi)|\le A/\xi+B'/\xi^2$ on $[7,\infty)$, with explicit rational constants ($C_0\approx8095.04$, $A\approx45.53$, $B'\approx1845.48$ in the formal proof). The shape $A/\xi+B'/\xi^2$ is the size of the summands: the second derivative of $\sinc(2\pi d\xi)=\sin(2\pi d\xi)/(2\pi d\xi)$ is $O(1/\xi)$, while that of a product $j_\ell(2\pi a\xi)j_\ell(2\pi b\xi)$ is $O(1/\xi^2)$, and $C_0$, $A$ and $B'$ are obtained by adding the absolute values of the coefficients. The interval $[0,583]$ is covered by $20\,319$ intervals on which this lower bound is at least $-\lambda$ (an independent adaptive subdivision in exact rational arithmetic uses $18\,602$ intervals).

\emph{Tail.} For $\xi\ge583$ we use $|\sinc(2\pi d\xi)|\le1/(2\pi d\xi)$ and, for arguments $x\ge(\ell+2)^2$, $|xj_\ell(x)|<3$. For $\ell\le7$ the last bound is the trigonometric majorant of Rayleigh's formula, which writes $xj_\ell(x)$ as a combination of $\sin x$ and $\cos x$ with coefficients polynomial in $1/x$; once $x\ge(\ell+2)^2$ those polynomials are strictly smaller than $3$, and the formalization proves the same comparison by elementary inequalities, in the sharper form $|xj_\ell(x)|\le3/2$ for $x\ge6.465$. With $T_1=\sum_d|c_d|/(2\pi d)\approx2.6303$ and $T_2=9\sum|c_{\ell,a,b}|/(4\pi^2ab)\approx64.856$ (with lower rational enclosures of $2\pi$), all Bessel arguments exceed $(\ell+2)^2$ once $\xi\ge88$, and
\[
|F(\xi)|\le\frac{T_1}{\xi}+\frac{T_2}{\xi^2}\le\frac{T_1}{583}+\frac{T_2}{583^2}\approx0.0047025<\lambda\qquad(\xi\ge583).
\]
For Theorem~\ref{thm:sharp} the tail starts at $\xi=699$ and $[0,699]$ is covered by $24\,064$ intervals.
\end{proof}

Numerically the minimum of $F+\lambda$ for Theorem~\ref{thm:main} is about $7.79\times10^{-4}$, attained near $\xi\approx0.7211$ and, up to $10^{-9}$, at several other frequencies: the profile equioscillates.

\subsection{Proofs of the main theorems}
\begin{proof}[Proof of Theorem~\ref{thm:main}]
Let $S$ be measurable and unit-avoiding and $L>2$. Periodize $S\cap[1,L-1]^3$ (Lemma~\ref{lem:periodize}). The inequalities~\eqref{eq:row} for the seventeen configurations and Proposition~\ref{prop:shell} for the shell block, with the weights of the certificate, give $\int F\,d\mu\le B$. Theorem~\ref{thm:floor} gives $F\ge-\lambda$, and Proposition~\ref{prop:inversion} gives $\vol(S\cap[1,L-1]^3)/L^3\le57/400$. The bound on $m_1(\R^3)$ follows from Lemma~\ref{lem:periodize} and the remark after it. If $C_1,\dots,C_7$ were measurable, unit-avoiding and covered $\R^3$, then Corollary~\ref{cor:cube} would be contradicted; hence $\chi_m(\R^3)\ge8$.
\end{proof}

\begin{proof}[Proof of Theorem~\ref{thm:sharp}]
Identical, with the second certificate. (For colourings, $L=1000$ already suffices: $7\cdot\frac{70911}{500000}\cdot1000^3=992\,754\,000<998^3=994\,011\,992$.)
\end{proof}

\subsection{Search and rationalization pipeline}
\label{sec:search}
\begingroup
\addtolength{\baselineskip}{0pt plus 0.2pt}
The certificates were found numerically and then rounded. Nothing in this subsection is used in the proofs, which rest only on the rational data of Appendix~\ref{app:data} and on the checks of Section~\ref{sec:lean}; we record the procedure because it applies unchanged to other thresholds and dimensions.

\emph{Master problem.} Given a pool of finite rows~\eqref{eq:row} and a bank of rational shell blocks, each with profile $F_c$ and constant $\beta_c$, a linear program minimizes $\lambda+\sum_cw_c\beta_c$ over $w\ge0$ and $\lambda\ge1.15\cdot10^{-3}$, subject to $\lambda+\sum_cw_cF_c(0)=1$ and $\lambda+\sum_cw_cF_c(\xi)\ge0$ for $\xi$ in a finite set $\Xi$; by Proposition~\ref{prop:inversion} its value is the bound $(B+\lambda)/(\Phi+\lambda)$, provided $F\ge-\lambda$ holds off $\Xi$ as well. The set $\Xi$ is enlarged by a Remez-type exchange: after each solve the profile is sampled up to the frequency beyond which its crude tail bound is below $\lambda$, local minima below $-\lambda$ are refined by parabolic steps and added to $\Xi$, for at most $14$ rounds. The dual solution is a discrete probability measure, an approximation of the extremal spectral measure; in the run from which the certificate of Theorem~\ref{thm:sharp} descends (master value $0.1418214$), $72\%$ of its mass lies in $\xi\in[0.66,0.78]$, around the first minimum of $\sinc(2\pi\xi)$ at $\xi\approx0.715$ and the lamellar frequency $1/\sqrt2$, and $9\%$ in $[1.55,1.76]$.

\emph{Shell blocks.} New blocks come from a semidefinite oracle (CVXPY with the Clarabel solver, SCS as fallback). For a fixed list of radii it optimizes all data of a shell block, $T$, $\tau$, $H_a,\dots,Y_a$, roles and supplies, $(b_0,z)$ and $W_\ell$ for $1\le\ell\le\ell_{\max}$, jointly with the weights of the finite rows, with the objective of the master problem on a grid of a few hundred frequencies. That grid contains the active frequencies of the previous master problem and, in the final runs, dense windows $\xi\in[0.67,0.78]$ and $[1.56,1.75]$ together with every frequency at which the previous rounded block had violated $F\ge-\lambda$. The constraints are (C1), $W_\ell\succeq0$ and $M_\ell+E_\ell\succeq0$ for $\ell\le\ell_{\max}$, $M_\ell\succeq0$ for the next nine values of $\ell$, and for larger $\ell$ the diagonal dominance of Remark~\ref{rem:conditions}, with $|P_\ell|$ tabulated up to $\ell=1000$ and the Bernstein inequality beyond. $T$ is restricted to pairs satisfying Lemma~\ref{lem:chord}, roles are offered for every multiset of three radii that forms a triangle whose three angle cosines lie in $[-0.94,0.94]$, and (C3) enters as linear constraints. Alternatively a block is priced against the dual measure of the last master problem and kept if its reduced cost is below $-10^{-5}$.

\emph{Radii.} The radii are inputs of the oracle, not variables. A candidate list is either one of a few hand-written seed lists of four to ten radii in $[0.12,1.17]$, or the radii of the heaviest block in the bank completed by randomly chosen points of $0.14+0.049\,\mathbb N$ at distance more than $0.019$ from them and more than $0.021$ from~$1$. The list is perturbed by independent Gaussian noise of standard deviation $0.023$ or $0.033$ and rounded to three decimals, which is why every radius has a denominator dividing $1000$ (a radius equal to $1$ is moved to $1.002$). A list survives only if its block receives positive weight in the next master problem. The chord and triangle structure is therefore chosen by the solver, not designed in advance: for the final eleven radii, $45$ of the $66$ pairs $R_i\le R_j$ admit a unit chord and $136$ of the $286$ multisets of three radii are admissible triangles, and the certificates use $21$, respectively $23$, of these pairs and put roles or supplies on $77$, respectively $88$, triangle orbits.

\emph{Finite configurations.} The pool was inherited from earlier, weaker certificates of the project and enlarged by column generation against the dual measure. For a family of integer quadratic forms with free vertex positions, the vertices are moved by L-BFGS to make the reduced cost, computed with the two-point function of the dual measure, as negative as possible, and are rounded to rationals with denominators at most $10^6$ before the weights are refitted. The families of Appendix~\ref{app:data} are: Boolean triangles $x_0(1-x_1)(1-x_2)+(1-x_0)x_1x_2\ge0$ on three collinear points (\texttt{tri-opt}) and further three-point rows (\texttt{rot3}); a $12$-point row on four tetrahedral rays at three radii whose layers are stretched independently, and an anisotropically stretched $4$-point row (\texttt{layer-fit}); deformations of existing rows from randomly perturbed starts (\texttt{FitQ3}); lifts $q(x)+y\,(a+b\cdot x)$ of a valid row $q$ by one further point $y$, valid exactly when $q(x)+a+b\cdot x\ge0$ on the cube, with $(a,b)$ found by linear programming on the masks where $q$ is tight (\texttt{flex}); rows on two overlapping mirror-image patches, valid because the minimum $m(s)$ over the exterior bits satisfies $m(s)+m(\sigma s)\ge0$ for every core mask $s$ and its reflection $\sigma s$ (\texttt{mirror}); and the sum of two hub-and-satellite cover inequalities that share satellites, with each shared edge charged once and an integer correction $K X_{h_1}X_{h_2}$ computed by maximizing over the shared satellites (\texttt{twohub}, selected from $1\,713$ starting assemblies). The $17$, respectively $18$, active rows are those that keep positive weight in the final master problem.

\emph{Rationalization.} The oracle output is rounded to integers over a common denominator ($10^4$ during exploration, $10^7$ for the final blocks) and symmetrized. Entries of $T$ on pairs without a unit chord and negative entries of the matrices that must be nonnegative are set to zero, the diagonal $-\tau$ is enlarged by $\max(n,4)$ units, and the supplies of each orbit are raised until (C3) holds exactly. Every semidefiniteness condition is then tested by exact elimination. While (C1) fails, $b_0$ and the diagonal of $M_0$ are raised by an integer exceeding the most negative eigenvalue, with $\tau$ lowered accordingly. For $\ell\le\ell_{\max}$ a bridge $W_\ell$ is kept only if $M_\ell$ is not positive semidefinite by itself, and is then raised by multiples of the identity until $W_\ell\succeq0$ and $M_\ell+E_\ell\succeq0$. This is why $\mathcal L=\{1,2,3,4,6,7\}$ skips $\ell=5$. After rounding, $M_\ell$ has a negative eigenvalue for each $\ell\in\mathcal L$ (from about $-0.93$ at $\ell=1$ to $-4.7\cdot10^{-4}$ at $\ell=7$ for Theorem~\ref{thm:main}), whereas $M_5$ is positive semidefinite on its own, with smallest eigenvalue about $1.2\cdot10^{-6}$ ($6.1\cdot10^{-7}$ for Theorem~\ref{thm:sharp}), as is $M_\ell$ for every $\ell\ge8$. So $W_5=0$, and the profile contains no product $j_5(2\pi a\xi)j_5(2\pi b\xi)$. Finally the weights of the master problem are rounded to multiples of $10^{-12}$, which makes $B$ and $\Phi$ exact rationals; a target $\rho_\star$ is fixed, and $\lambda$ is defined by $(B+\lambda)/(\Phi+\lambda)=\rho_\star$. Only then is $F\ge-\lambda$ proved (Theorem~\ref{thm:floor}). For Theorem~\ref{thm:main} the target $57/400$ is generous: numerically the same profile would support about $0.1418$, and the resulting margin $\min(F+\lambda)\approx7.8\cdot10^{-4}$ lets the fixed-point mesh of Section~\ref{sec:lean} close with only $20\,320$ nodes. The certificate of Theorem~\ref{thm:sharp} merges the two blocks of that run, which have identical radii (all coefficients are checked to be unchanged by the merge), and is pinned at $70911/500000$, where the margin is only about $10^{-6}$. The search code is not part of the trusted base and is not needed to check the certificates.

\endgroup
\section{Machine verification and formalization in Lean~4}
\label{sec:lean}

\subsection{The formal statement}
Large computations have been part of discrete geometry for decades, and the formal proof of the Kepler conjecture~\cite{Hales2017} showed that they can be brought entirely inside a proof assistant. We follow that model. The following theorem is proved in Lean~4~\cite{Lean4} with Mathlib~\cite{Mathlib2020}. It quantifies over seven Lebesgue measurable subsets of $\mathtt{Fin\ 3}\to\R$ (in Mathlib, Lebesgue measurability is \texttt{NullMeasurableSet} for the volume) and states that they cannot avoid squared Euclidean distance $1$ and cover space. On $\mathtt{Fin\ 3}\to\R$ Mathlib's \texttt{dist} is the sup metric, so the Euclidean distance is written out; the same file proves the Borel variant, the variant on $\mathtt{EuclideanSpace}\ \R\ \mathtt{(Fin\ 3)}$ with $\mathtt{dist\ x\ y}\ne1$, and the cube bound of Theorem~\ref{thm:main}.

\medskip
\begin{lrbox}{\leanbox}
\begin{minipage}{\dimexpr\textwidth-2\fboxsep-2\fboxrule\relax}
\small
\begin{alltt}
theorem R3Cert.Chi8.no_seven_measurable_unit_avoiding_cover :
    \(\neg\) \(\exists\) C : Fin 7 \(\to\) Set (Fin 3 \(\to\) \(\mathbb{R}\)),
      (\(\forall\) i, NullMeasurableSet (C i)) \(\land\)
      (\(\forall\) i, \(\forall\) x \(\in\) C i, \(\forall\) y \(\in\) C i, \(\sum\) j, (x j - y j) ^ 2 \(\neq\) 1) \(\land\)
      (\(\bigcup\) i, C i) = Set.univ

#print axioms R3Cert.Chi8.no_seven_measurable_unit_avoiding_cover
-- depends on axioms: [propext, Classical.choice, Quot.sound]
\end{alltt}
\end{minipage}
\end{lrbox}
\noindent\fbox{\usebox{\leanbox}}
\medskip

Every name in the statement is a Mathlib or core Lean definition; in particular, no definition of the project enters the statement, so the reader does not need to inspect any project definition to understand what has been proved. The three axioms are propositional extensionality, the axiom of choice and quotient soundness, which underlie all of Mathlib. The same report holds for the box-density form of Theorem~\ref{thm:main}, for the Borel and Euclidean-space variants, and for the formalization of Theorem~\ref{thm:lamellar}. A scan of all $2631$ source files of the project finds no occurrence of \texttt{sorry}, \texttt{admit}, \texttt{native\_decide}, user-declared axioms, \texttt{implemented\_by}, external functions or \texttt{debug.skipKernelTC}.

\subsection{Architecture}
\begin{figure}[t]
\centering
\includegraphics[width=0.94\textwidth]{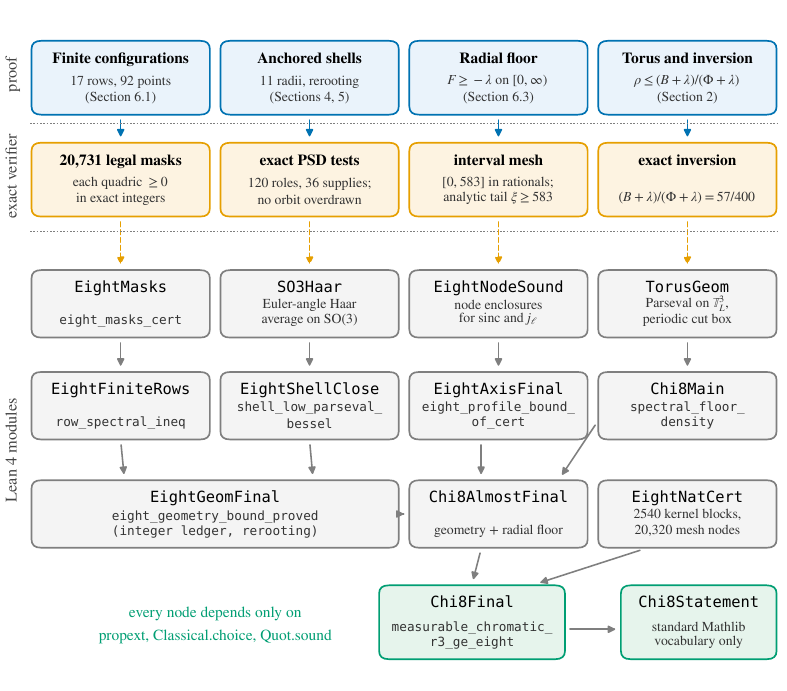}
\caption{From the mathematical argument (top row) through the exact rational verifier (middle row) to the Lean modules (bottom). Solid arrows are import paths in the Lean development, with transitive imports collapsed. The development is acyclic. The final theorem \texttt{measurable\_chromatic\_\allowbreak r3\_ge\_eight} of \texttt{Chi8Final} uses project definitions; \texttt{Chi8Statement} restates it in standard Mathlib vocabulary as \texttt{no\_seven\_measurable\_\allowbreak unit\_avoiding\_cover}.}
\label{fig:dag}
\end{figure}

Figure~\ref{fig:dag} shows how the parts of the proof are distributed. The formalization contains $86$ hand-written or generated modules ($49\,780$ lines) besides the $2540$ mesh blocks ($149\,855$ lines); these $2626$ files are the import closure of the final statement, and the five sources outside it are the package root \texttt{LeanFormal.lean}, the placeholder \texttt{Basic.lean}, the superseded audit \texttt{Audit.lean}, the seven-colour closing file \texttt{TorusClose.lean} and the axiom-report driver \texttt{Chi8FinalAudit.lean}, so that $2626+5=2631$. Table~\ref{tab:modules} matches the statements of this paper with Lean declarations.

\begin{table}[t]
\centering
\footnotesize
\begin{tabular}{@{}>{\raggedright\arraybackslash}p{0.33\textwidth}>{\raggedright\arraybackslash}p{0.25\textwidth}>{\raggedright\arraybackslash}p{0.34\textwidth}@{}}
\toprule
Statement & Module & Main declaration\\
\midrule
Lemma~\ref{lem:periodize}, Proposition~\ref{prop:inversion} & \texttt{TorusGeom}, \texttt{Chi8Main} & \texttt{spectral\_floor\_density}\\
Lemma~\ref{lem:moments}, Haar averaging & \texttt{SO3Haar}, \texttt{EightShellClose} & \texttt{shell\_low\_parseval\_bessel}\\
Lemmas~\ref{lem:chord}--\ref{lem:boolean}, Proposition~\ref{prop:shell} & \texttt{EightGeomReroot}, \texttt{EightShellLedger}, \texttt{EightGeomFinal} & \texttt{shell\_ledger}, \texttt{zr\_roles}, \texttt{eight\_geometry\_bound\_proved}\\
Inequality~\eqref{eq:row}, legal masks & \texttt{EightMasks}, \texttt{EightFiniteRows} & \texttt{eight\_masks\_cert}, \texttt{row\_spectral\_ineq}\\
Theorem~\ref{thm:floor} & \texttt{EightNatCert}, \texttt{EightAxisFinal} & \texttt{eight\_nat\_axis\_cert}, \texttt{eight\_profile\_bound\_of\_cert}\\
Theorem~\ref{thm:main} & \texttt{Chi8Final}, \texttt{Chi8Statement} & \texttt{unit\_avoiding\_box\_\allowbreak density\_le}, \texttt{no\_seven\_measurable\_\allowbreak unit\_avoiding\_cover}\\
Theorem~\ref{thm:lamellar} & \texttt{LamellarObstruction} & \texttt{lamellar\_homogeneous\_obstruction}\\
\bottomrule
\end{tabular}
\caption{Correspondence between the paper and the Lean development.}
\label{tab:modules}
\end{table}

\subsection{The radial floor in the kernel}
The mesh of Theorem~\ref{thm:floor} has $20\,320$ nodes on $[0,583]$, at multiples of $2^{-25}$. At each node, enclosures of all $\sinc$ terms and Bessel products are computed in fixed-point integer arithmetic with scale $10^{12}$ by a Lean function whose soundness is a theorem: for every node and every frequency the computed interval contains the true value. The Boolean statement that every consecutive pair of nodes satisfies the curvature test is split into $2540$ blocks of eight intervals (seven in the last block). Each block is a separate module whose node values are proved by \texttt{decide +kernel}, i.e.\ by evaluation in the trusted kernel; the blocks are glued by a lemma on concatenation of chains. Compiling the blocks took about $42$ CPU-hours (median $54$ seconds per block); the gluing module and the final theorem take under a minute.

\subsection{The exact rational verifier}
\label{sec:verifier}
Independently of Lean, a verifier written with the Python standard library only (integers and fractions, no floating point) rebuilds every coefficient from the certificate data: it recomputes squared distances from coordinates, enumerates all legal masks, checks every positive semidefiniteness condition by exact elimination, checks the orbit balance, reassembles the profile, checks the density inversion, and runs the adaptive interval subdivision and the tail bound of Theorem~\ref{thm:floor}. On the two certificates it reports
\begin{center}
\footnotesize
\begin{tabular}{@{}lrrrrrr@{}}
\toprule
& bound & legal masks & $\sinc$ terms & Bessel products & intervals & time\\
\midrule
Theorem~\ref{thm:main} & $57/400$ & $20\,731$ & $167$ & $484$ & $18\,602$ & $81$\,s\\
Theorem~\ref{thm:sharp} & $70911/500000$ & $78\,067$ & $180$ & $485$ & $24\,064$ & $108$\,s\\
\bottomrule
\end{tabular}
\end{center}
(single-threaded Python~3.11 on a desktop computer). The verifier is a single file of about $600$ lines with no dependencies; each line of the table is reproduced by \texttt{python verify\_chi8\_rational.py certs/eight.json}, respectively \texttt{certs/sharp.json}. A second script, \texttt{verify\_fcc\_and\_stats.py}, also restricted to the standard library and running in a few seconds, recomputes the near miss of Section~\ref{sec:lamellar}, the counts and constants of Section~\ref{sec:certificates} and the arithmetic of Corollary~\ref{cor:cube}.

\subsection{Trust base and reproducibility}
The trusted base of Theorem~\ref{thm:main} is the Lean~4 kernel (version 4.37.0-rc1), Mathlib at commit \texttt{31ce06ea}, and the three axioms listed above. The finite computations are performed inside the kernel; no compiled code is trusted. The build was audited for consistency: every one of the $2626$ modules in the import closure of the final statement has a compiled file that is not older than its source, and recompiling the first mesh block, two geometry modules whose sources were edited after their first compilation, the gluing module and the two final modules a second time into a scratch directory reproduces each compiled file byte for byte. The paper's arithmetic (Corollary~\ref{cor:cube} and the constants of Section~\ref{sec:block}) is re-derived by the rational verifier.

\section{Concluding remarks}
\label{sec:conclusion}

Theorem~\ref{thm:lamellar} isolates the obstruction that the anchored inequalities overcome: homogeneous two-point information cannot distinguish the lamellar phase from a unit-avoiding set. It is natural to ask for the analogous barrier for anchored certificates. The next threshold, $m_1(\R^3)<1/8$, would give $\chi_m(\R^3)\ge9$; our certificates stop at $0.1418$, and we do not know whether shells around a single occupied point can reach $1/8$, or whether anchoring at pairs of points is needed. The same construction applies verbatim in the plane, with circles instead of spheres, Chebyshev polynomials $T_\ell$ instead of $P_\ell$ and Bessel functions $J_\ell$ instead of $j_\ell$ (for $\ell\ge1$ the angular multiplicity is $2$, rather than $2\ell+1$), and in higher dimensions. The four-dimensional case, and a hierarchy of anchored relaxations that converges to $m_1$ in every dimension, are treated in a companion paper.

\appendix

\section{Certificate data}
\label{app:data}

The certificates are the files \texttt{certs/eight.json} (Theorem~\ref{thm:main}) and \texttt{certs/sharp.json} (Theorem~\ref{thm:sharp}). Every number in them is an integer or a decimal fraction written as a string; floating-point literals are rejected by the verifier. Their rows are, in order:

\smallskip
\noindent\textbf{Theorem~\ref{thm:main}} (17 rows, $92$ points): \texttt{SHELL} (2), \texttt{tri-opt-4-6} (3), \texttt{tri-opt-0-0} (3), \texttt{rot3-3-82} (3), \texttt{layer-fit-2-9} (12), \texttt{layer-fit-0-8} (4), \texttt{flex-0-63-0} (5), \texttt{flex-0-95-1} (13), \texttt{flex-0-95-0} (13), \texttt{flex-3-9-1} (5), \texttt{tri-opt-4-3} (3), \texttt{mirror-0-10} (5), \texttt{mirror-1-94} (3), \texttt{mirror-1-89} (3), \texttt{mirror-1-112} (5), \texttt{mirror-2-105} (5), \texttt{mirror-2-121} (5), and one shell block with weight $443671020659/10^{12}$.

\smallskip
\noindent\textbf{Theorem~\ref{thm:sharp}} (18 rows, $97$ points): \texttt{SHELL} (2), \texttt{tri-opt-4-6} (3), \texttt{tri-opt-0-0} (3), \texttt{rot3-3-82} (3), \texttt{layer-fit-2-9} (12), \texttt{layer-fit-0-8} (4), \texttt{FitQ3-15} (4), \texttt{flex-0-63-0} (5), \texttt{flex-0-95-0} (13), \texttt{tri-opt-2-2} (3), \texttt{flex-3-9-1} (5), \texttt{tri-opt-4-3} (3), \texttt{mirror-0-10} (5), \texttt{mirror-1-94} (3), \texttt{mirror-1-89} (3), \texttt{mirror-1-112} (5), \texttt{mirror-2-121} (5), \texttt{twohub-1-3-12-4-2} (16), and one shell block with weight $1$.

\smallskip
In the shell block, the keys \texttt{R}, \texttt{T}, \texttt{triplets}, \texttt{trifund}, \texttt{tau}, \texttt{upper}, \texttt{lower}, \texttt{occ\_single}, \texttt{vac\_mixed}, \texttt{occ\_empty}, \texttt{joint0} and \texttt{jointW} hold, respectively, the radii, the unit-chord matrix $T$, the roles, the supplies, the vector $\tau$, the matrices $H_a$, $V_a$, $F_a$, $X_a$, $Y_a$, the tangent data $(b_0,z)$ and the matrices $W_\ell$ of Proposition~\ref{prop:shell}. SHA-256 digests:
\begin{center}
\scriptsize
\begin{tabular}{@{}ll@{}}
\toprule
\texttt{certs/eight.json} & \texttt{9973c2746544f640ddfa32d7ad7e22c0cdd6e5406407a961da947af81b47204b}\\
\texttt{certs/sharp.json} & \texttt{a8a0df8ef3a551e2c43d7f08ae8f4af661a00f4a291d5f98738bee040752843d}\\
\texttt{verify\_chi8\_rational.py} & \texttt{c31787e99d6c5ac374ce666774f2998a6165079a60d7b330841435ec10c6a8f9}\\
\texttt{verify\_fcc\_and\_stats.py} & \texttt{635b57fc8587b9a70da1ffd20132a0f2bb2971acef13df0f8664dd1831ece3f9}\\
\bottomrule
\end{tabular}
\end{center}

\section*{Data availability}
The two certificates, the exact rational verifier, the script \texttt{verify\_fcc\_and\_stats.py}, the formal statement \texttt{Chi8Statement.lean} and the axiom audit are ancillary files of the arXiv version of this paper. These files, the figure script and the complete Lean~4 project are deposited in a permanent Zenodo record, \url{https://doi.org/10.5281/zenodo.24761764}, together with SHA-256 checksums. All computations claimed in this paper can be repeated from these files.

\section*{Declaration of AI use}
This research was conceived, planned, and directed entirely by the author, who determined the research direction, proof architecture, and formulation of all results. Large language model assistants (chiefly Anthropic's Claude and xAI's Grok models within the Cursor environment) were used strictly under the author's direction as coding and drafting tools for candidate exploration, Python verification scripts, Lean~4 proof scripts, figure generation, and manuscript drafting. The author has personally read all cited sources in the bibliography, independently verified every mathematical argument in the manuscript line by line by hand, and independently re-executed all exact verification scripts as well as the complete Lean~4 build and axiom audit without any AI assistant. All numerical and formal claims can be reproduced directly from the accompanying archive without relying on any language model. The AI tools are not authors, and the author takes full and sole responsibility for the entire content of this paper.


\end{document}